\documentclass[10pt, a4paper, reqno, twoside]{amsart}

\usepackage{amsmath, amsfonts, amsthm, amssymb, mathtools, multicol, scalefnt, relsize, mathbbol, graphicx, enumitem, xcolor, slashed, todonotes, xfrac, fullpage, autobreak, lipsum, tikz}
\usetikzlibrary{arrows.meta}
\usepackage[mathscr]{euscript}
\usepackage[T1]{fontenc}
\usepackage[latin1]{inputenc}
\usepackage[all]{xy}
\setlist[itemize]{itemsep=0pt, parsep=0pt, partopsep=0pt, topsep=1pt, leftmargin=30pt}
\usepackage{tikz-cd}

\usepackage[hypertexnames=false,
backref=page,
    pdftex,
    pdfpagemode=UseNone,
    breaklinks=true,
    extension=pdf,
    colorlinks=true,
    linkcolor=blue,
    citecolor=blue,
    urlcolor=blue,
]{hyperref}

\theoremstyle{plain}
\newtheorem{theorem}{Theorem}[section]
\newtheorem{lemma}[theorem]{Lemma}
\newtheorem{corollary}[theorem]{Corollary}
\newtheorem{proposition}[theorem]{Proposition}

\theoremstyle{definition}
\newtheorem{definition}[theorem]{Definition}

\newtheorem{remark}[theorem]{Remark}

\theoremstyle{plain}
\newtheorem{thmint}{Theorem}

\newtheorem{corint}[thmint]{Corollary}

\DeclareSymbolFontAlphabet{\mathbb}{AMSb}
\DeclareSymbolFontAlphabet{\mathbbl}{bbold}

\makeatletter
\@namedef{subjclassname@2020}{\textup{2020} Mathematics Subject Classification}
\makeatother

\allowdisplaybreaks[4]

\title[]{Global stability of the pluriclosed flow on \\ compact Bismut flat manifolds}

\author{Giuseppe Barbaro}
\address{Giuseppe Barbaro\newline
		\indent Instituto de Ciencias Matem\'aticas (ICMAT), CSIC - UAM - UC3M - UCM\newline 
			\indent Nicol\'as Cabrera 13--15, 28049 Madrid, Spain}
\email{giuseppe.barbaro@icmat.es}

\author{Francesco Pediconi}
\address{Francesco Pediconi \newline
    \indent Dipartimento di Scienze Matematiche ``Giuseppe Luigi Lagrange'' Politecnico di Torino, \newline
    \indent Corso Duca degli Abruzzi 24, 10129 Torino, Italy}
\email{francesco.pediconi@polito.it}

\subjclass[2020]{53C55, 53E30, 53B35}
\keywords{Bismut connection; pluriclosed metrics; pluriclosed flow; Bismut flat metrics.}
\thanks{All authors are members of GNSAGA of INdAM. The first named author is supported by the European Union's Horizon Europe research and innovation programme under the Marie Sk{\l}odowska-Curie Actions (Grant agreement No. 101273232 - SURF FLOW; HORIZON-MSCA-2025-PF). \\ \indent In the preparation of this manuscript, AI tools were used for proofreading and improving the exposition.}
\begin{document}

\begin{abstract}
We prove the global stability of the pluriclosed flow on compact complex manifolds admitting a Bismut flat metric, that is, each solution exists for all positive times and converges to a Bismut flat metric. To this end, we show that each positive $(1,1)$-class in the Aeppli cohomology contains a Bismut flat metric. As a consequence, we prove that there are no nonflat Bismut Hermitian Einstein metrics on these manifolds.
\end{abstract}

\maketitle

%\tableofcontents

\section{Introduction}
\setcounter{equation} 0

Given a complex manifold $(M,J)$ endowed with a pluriclosed metric $\omega_0$, i.e., satisfying $\mathrm{d}J\mathrm{d}\omega_0 = 0$, the \emph{pluriclosed flow} evolves $\omega_0$ within the class of pluriclosed metrics according to the parabolic equation
\begin{equation} \label{eq:PCflow}
\partial_t\, \omega(t) = -\rho(\omega(t))^{1,1} \,\, , \quad \omega(0) = \omega_0 \,\, ,
\end{equation}
where $\rho(\omega)^{1,1}$ denotes the $(1,1)$-component of the \emph{Bismut Ricci form}, obtained by taking the complex trace of the curvature of the \emph{Bismut connection} over its endomorphism component. The flow \eqref{eq:PCflow} was introduced by Streets and Tian in \cite{MR2673720} with the aim of extending the analytic techniques of the \emph{K{\"a}hler--Ricci flow} to the study of non-K{\"a}hler complex manifolds. Since then, the long-time behaviour of the flow has been extensively studied in the literature (see, e.g., \cite{MR3319954, MR3511471, MR3462132, MR3957836, MR3808262, GFJS, MR4687765, MR4863955, MR5055315, FLS24, FSV26}). Among these results, in \cite[Theorem 1.2]{GFJS}, the authors studied the long-time behaviour of the flow in the presence of a background \emph{Bismut flat metric}, i.e., a Hermitian metric whose Bismut curvature tensor vanishes identically. They proved that on a compact complex manifold $(M,J)$ admitting a Bismut flat metric $\omega_{BF}$, the pluriclosed flow starting from $\omega_0$ exists for all positive times and converges smoothly to a Bismut flat metric, provided that $[\partial\omega_0]_{\bar{\partial}} = [\partial\omega_{BF}]_{\bar{\partial}}$ in the Dolbeault cohomology group $H^{2,1}_{\bar{\partial}}(M,J)$. Our main result strengthens \cite[Theorem 1.2]{GFJS} by removing the cohomological assumption on the initial metric. More precisely, we show that the existence of a Bismut flat metric alone suffices to guarantee global existence and smooth convergence of the pluriclosed flow to a Bismut flat metric for every initial data.

\begin{thmint} \label{thmint:MAIN-A}
Let $(M,J)$ be a compact complex manifold that admits a Bismut flat metric. Then, every pluriclosed flow solution $\omega_t$ on $(M,J)$ exists for all $t \geq 0$, remains in the Aeppli cohomology class of $\omega_0$, and converges smoothly to a Bismut flat metric $\omega_{\infty}$ as $t \to +\infty$.
\end{thmint}

This result is a non-K{\"a}hler analogue of \cite[Main Theorem]{MR0799272}, which states that, on a compact K{\"a}hler manifold with vanishing first Chern class, the K{\"a}hler--Ricci flow exists for all positive times and converges to the unique K{\"a}hler--Ricci flat metric in the initial K{\"a}hler class (see also \cite{ChLi26, St26}). We remark that, in contrast to the K{\"a}hler case, the limit Bismut flat metric $\omega_{\infty}$ in Theorem \ref{thmint:MAIN-A} may depend on the initial metric, even within a fixed Aeppli class. \smallskip

The proof of Theorem \ref{thmint:MAIN-A} relies on the cohomological properties of compact Bismut flat manifolds. Indeed, the $\partial$ operator induces a well-defined map $H^{1,1}_{A}(M,J) \to H^{2,1}_{\bar{\partial}}(M,J)$. This allows the cohomological assumption in \cite[Theorem 1.2]{GFJS} to be verified in terms of \emph{Aeppli cohomology}, which provides a more natural framework for the study of pluriclosed metrics. The problem of global stability thus reduces to showing that every positive $(1,1)$-Aeppli class admits a Bismut flat representative, proved in Theorem \ref{thm:Bspace}. This strategy has already been successfully employed to establish the global stability of the pluriclosed flow on the Hopf surface and the Calabi--Eckmann threefold \cite[Example 2.7, Example 2.8]{GFJS}, compact simple Lie groups of rank two \cite{MR4863955}, compact Bismut flat manifolds with finite fundamental group \cite[Theorem 4.3]{Barb24}, and compact Lie groups \cite[Theorem 8.10]{Lau26}. Theorem \ref{thmint:MAIN-A} settles the general case, without any assumption on homogeneity or restriction on the fundamental group.

Our approach combines the structure theory of compact Bismut flat manifolds with the cohomological theory of transversely K{\"a}hler foliations. Indeed, by \cite[Theorem 1]{MR4127891}, every compact Bismut flat manifold is finitely covered by a \emph{local Samelson space}, and every such space admits a \emph{transversely K{\"a}hler holomorphic abelian foliation} (see Definition \ref{def:holabfol}, Definition \ref{def:transK} and Proposition \ref{prop:transK}). Moreover, by \cite[Theorem 4.13]{MR3918619} and \cite[Theorem C]{MR4831838}, the Aeppli cohomology of local Samelson spaces can be computed in terms of the \emph{basic Dolbeault cohomology} of these foliations and their basic curvature forms. The resulting cohomological model is analogous to that of principal holomorphic torus bundles over compact K{\"a}hler manifolds \cite{MR1255937}, with the basic Dolbeault cohomology of the foliation playing the role of the Dolbeault cohomology of the base. \smallskip

By \cite[Theorem 1.2 (b)]{MR4848580}, the static points of the pluriclosed flow are precisely the pluriclosed metrics with vanishing Bismut Ricci form. These are known in the literature as \emph{Bismut Hermitian Einstein metrics} (\emph{BHE}, for short) \cite{GFJS, MR4284898}. In physics, they arise naturally as solutions to supergravity equations derived from the string effective action \cite{MR1822270, MR1648555, MR3110582}, while in mathematics, they have recently attracted considerable interest as non-K\"ahler Calabi--Yau metrics \cite{MR2406264, Barb24, MR5008125, MR5084158, Lau26, FoGF26, PoRa26, ApLaLe26, ApLaLeRo26}.

Prior to the recent construction of the first compact BHE examples with non-trivial holonomy \cite{ApLaLe26, ApLaLeRo26, PoRa26}, the study of this geometry was largely characterised by rigidity theorems \cite{Barb24, MR5008125, Lau26}. More precisely, we say that a BHE manifold is \emph{rigid} if its Hermitian universal covering splits holomorphically and isometrically as the product of a K{\"a}hler--Ricci flat factor and a Bismut flat factor. By \cite[Theorem 1.1]{MR5084158}, a compact BHE manifold $(M,J,g)$ is rigid if and only if it has parallel Bismut torsion, and by \cite[Theorem B]{MR5124088} this implies that a finite cover of $M$ splits as above. Notably, the rigidity results for compact complex homogeneous spaces in \cite{Barb24, Lau26} were proved by a parabolic argument based on special cases of the global stability result established in Theorem \ref{thmint:MAIN-A}. In the same spirit, Theorem \ref{thmint:MAIN-A} yields the following corollary.

\begin{corint} \label{corint:MAIN-B}
Let $(M,J)$ be a compact complex manifold that admits a Bismut flat metric. Then, every Bismut Hermitian Einstein metric on $(M,J)$ is Bismut flat.
\end{corint}

In particular, Corollary \ref{corint:MAIN-B} rules out the existence of non-rigid BHE metrics on compact complex manifolds admitting a Bismut flat metric, even in the absence of any symmetry assumptions. \medskip

The paper is organized as follows. Section \ref{sect:prel} collects some background material. Section \ref{sect:locSam} is devoted to the description of local Samelson spaces. In Section \ref{sect:cohom}, we compute the Aeppli cohomology of these spaces. In Section \ref{sect:final}, we prove Theorem \ref{thmint:MAIN-A} and Corollary \ref{corint:MAIN-B}. Finally, Appendix \ref{appendix} contains a proof of the Cartan--Schouten Theorem and a proof of Proposition \ref{prop:Bflat}.

% \medskip

% \noindent {\itshape Acknowledgements.\ } The authors would like to thank  for their comments and interest.

\medskip
\section{Preliminaries} \label{sect:prel}
\setcounter{equation} 0

\subsection{Basic definitions on Hermitian manifolds} \hfill \par

Let $(M^{2n}, J, g)$ be a complete Hermitian manifold of complex dimension $n$. Throughout the paper, we assume $M$ to be connected. We denote by $\mathrm{d}$ the exterior derivative, by $D$ the Levi-Civita connection, and by $\omega \coloneqq g(J\cdot,\cdot)$ the fundamental $2$-form.

We denote by $\Omega^{p,q}(M,J)$ the complex vector space of $(p,q)$-forms on $(M,J)$. We consider the action of $J$ on covectors defined by $J\alpha \coloneqq \alpha \circ J^{-1}$ and extend it naturally to differential forms of arbitrary degree. With this convention, we have $J\alpha = \mathtt{i}^{q-p}\alpha$ for every $\alpha \in \Omega^{p,q}(M,J)$. We also set
$$
\mathrm{d}^c \coloneqq -J^{-1} \circ \mathrm{d} \circ J \,\, .
$$
With these conventions, it follows that
$$
\mathrm{d} = \partial + \bar{\partial} \,\, , \quad
\mathrm{d}^c = -\mathtt{i}(\partial - \bar{\partial}) \,\, , \quad
\mathrm{d}\mathrm{d}^c = 2\mathtt{i}\partial\bar{\partial} \,\, .
$$
We denote by $H^{\bullet}(M)$ the de Rham cohomology of $M$, by $H^{\bullet,\bullet}_{\bar{\partial}}(M,J)$ the Dolbeault cohomology of $(M,J)$, and by
$$
H^{p,q}_{A}(M,J) \coloneqq
\frac{\mathrm{Ker}\big(\partial\bar{\partial} : \Omega^{p,q}(M,J)\to\Omega^{p+1,q+1}(M,J) \big)}{\mathrm{Im}\big(\partial : \Omega^{p-1,q}(M,J) \to \Omega^{p,q}(M,J) \big) + \mathrm{Im}\big( \bar{\partial}:\Omega^{p,q-1}(M,J) \to \Omega^{p,q}(M,J)\big)}
$$
the \emph{Aeppli cohomology of $(M,J)$} in bidegree $(p,q)$.

We recall that the \emph{Bismut connection} of $(M,J,g)$ is defined by
\begin{equation} \label{eq:Bismutcon}
\nabla \coloneqq D +\tfrac{1}{2}g^{-1}H \,\, , \quad H \coloneqq -\mathrm{d}^c\omega =
\mathrm{d}\omega(J\cdot,J\cdot,J\cdot) \,\, .
\end{equation}
Notice that the tensor field $g^{-1}H$ coincides with the torsion of $\nabla$, i.e.,
$$
(g^{-1}H)(X,Y) = \nabla_XY -\nabla_YX -[X,Y] \,\, .
$$
By \cite{MR1006380, MR1456265}, the Bismut connection is the unique linear connection on $(M,J,g)$ that preserves the Hermitian structure, \emph{i.e.}, $\nabla J = \nabla g=0$, and has \emph{totally skew-symmetric torsion}. We denote by
$$
R(X,Y).Z \coloneqq \nabla_X\nabla_YZ -\nabla_Y\nabla_XZ -\nabla_{[X,Y]}Z
$$
the \emph{Bismut curvature} of $(M,J,g)$. The Hermitian metric $g$ is called \emph{Bismut flat} if $R = 0$.

\subsection{Transversely K{\"a}hler holomorphic abelian foliations} \hfill \par

Let $(M,J)$ be a complex manifold. Assume that $\mathfrak{f}$ is an abelian Lie algebra of complete real holomorphic vector fields on $M$ satisfying the following hypotheses:
\begin{itemize}
\item $\mathfrak{f}$ is \emph{free}, namely, the rank of the evaluation map $\mathrm{ev}_x : \mathfrak{f} \to T_xM$ is maximal for any $x \in M$;
\item $\mathfrak{f}$ is \emph{$J$-invariant}, namely, $J\mathfrak{f} = \mathfrak{f}$.
\end{itemize}
Then, $\mathfrak{f}$ gives rise to a regular distribution $\mathbf{F} \subset TM$, with $\mathbf{F}_x \coloneqq \mathrm{ev}_x(\mathfrak{f})$ for all $x \in M$. By the Frobenius Theorem, $\mathbf{F}$ is integrable, and each of its maximal connected integral submanifolds is an immersed complex submanifold of $(M,J)$, called an \emph{$\mathfrak{f}$-orbit}.

\begin{definition} \label{def:holabfol}
Let $(M,J)$ be a complex manifold. A \emph{holomorphic abelian foliation} is a regular foliation $\mathcal{F}$ whose leaves are the $\mathfrak{f}$-orbits, for some free, $J$-invariant, abelian Lie algebra $\mathfrak{f}$ of complete real holomorphic vector fields on $M$.
\end{definition}

Let $\mathcal{F}$ be a holomorphic abelian foliation on $(M,J)$ generated by $\mathfrak{f}$. We say that a tensor field $\Phi$ on $M$ is \emph{$\mathfrak{f}$-invariant} if $\mathcal{L}_V\Phi =0$ for every $V \in \mathfrak{f}$. A form $\alpha$ on $M$ is said to be \emph{horizontal} if $V \lrcorner \alpha = 0$ for every $V \in \mathfrak{f}$, and \emph{basic} if it is both $\mathfrak{f}$-invariant and horizontal. We denote by $\Omega^{p,q}(M,J,\mathcal{F})$ the complex vector space of basic $(p,q)$-forms on $(M,J,\mathcal{F})$. It is straightforward to check that if $\alpha$ is a basic form, then both $\mathrm{d}\alpha$ and $\mathrm{d}^c\alpha$ are basic forms. This gives rise to the following cohomology spaces:
\begin{itemize}
\item[$i$)] the \emph{basic de Rham cohomology spaces} $H^{\bullet}(M,\mathcal{F})$;
\item[$ii$)] the \emph{basic Dolbeault cohomology spaces} $H^{\bullet,\bullet}_{\bar{\partial}}(M,J,\mathcal{F})$.
\end{itemize}
We also introduce the following notion, which will play a role in the proof of our main results.

\begin{definition} \label{def:transK}
Let $(M,J)$ be a complex manifold, and let $\mathcal{F}$ be a holomorphic abelian foliation on $(M,J)$. We say that $\mathcal{F}$ is \emph{transversely K{\"a}hler} if there exists a real closed form $\omega \in \Omega^{1,1}(M,J,\mathcal{F})$ such that, for all $x \in M$, it holds $\omega_x(v,Jv) \geq 0$ for all $v \in T_xM$ and $\omega_x(v,Jv) =0$ if and only if $v \in \mathbf{F}_x$.
\end{definition}

When $M$ is compact and $\mathfrak{f}$ preserves a Hermitian metric on $(M,J)$, the group generated by the flows of the vector fields in $\mathfrak{f}$ is a connected abelian Lie subgroup of a compact torus of holomorphic isometries of $M$. By the freeness of $\mathfrak{f}$, this subgroup acts locally freely on $M$. If, in addition, the leaves of $\mathcal{F}$ are closed, then $\mathfrak{f}$ integrates to an effective, almost-free action of a torus $\mathsf{F}$ by biholomorphisms. In this case, the quotient $M/\mathsf{F}$ inherits a complex orbifold structure for which the projection $\pi : M \to M/\mathsf{F}$ is a holomorphic principal orbibundle map, and $\mathcal{F}$ is the foliation by the fibres of $\pi$.

The existence of an $\mathfrak{f}$-invariant Hermitian metric also ensures that a transversely K{\"a}hler holomorphic abelian foliation on a compact complex manifold admits a \emph{basic Hodge decomposition}, regardless of whether its leaves are closed.

\begin{theorem} \label{thm:thodge}
Let $(M,J)$ be a compact complex manifold, and let $\mathcal{F}$ be a transversely K{\"a}hler holomorphic abelian foliation on $(M,J)$ generated by $\mathfrak{f}$. Assume that $(M,J)$ admits an $\mathfrak{f}$-invariant Hermitian metric. Then,
$$
H^k(M,\mathcal{F}) \otimes \mathbb{C} = \bigoplus_{p+q=k} H^{p,q}_{\bar{\partial}}(M,J,\mathcal{F})
$$
for all $k \geq 0$.
\end{theorem}

\begin{proof}
Since $M$ is compact and oriented, the above observation together with \cite[Proposition 4.8]{MR3918619} implies that $\mathcal{F}$ is \emph{homologically oriented}. The claim then follows by \cite[Th{\'e}or{\`e}me 3.4.6]{MR1042454}.
\end{proof}

\medskip
\section{Compact Bismut flat manifolds} \label{sect:locSam}
\setcounter{equation} 0

Let $\mathsf{K}$ be a simply-connected, semisimple, compact Lie group, let $\ell \in \mathbb{N}$ be such that $\ell + \mathrm{rank}(\mathsf{K})$ is even, and set $\mathsf{G} \coloneqq \mathbb{R}^\ell \times \mathsf{K}$. A left-$\mathsf{G}$ invariant, integrable almost complex structure $I$ on $\mathsf{G}$ is called a \emph{Samelson complex structure} if it is right-$\mathsf{T}$ invariant for some maximal torus $\mathsf{T} \subset \mathsf{K}$. By \cite{MR994129} (see also \cite{MR5010304}), every left-$\mathsf{G}$ invariant, integrable almost complex structure $I$ on $\mathsf{G}$ is a Samelson complex structure, and the corresponding maximal torus $\mathsf{T}$ is uniquely determined. In the following, for every subgroup $\mathsf{H} \subset \mathsf{G}$, we denote by $\mathsf{H}_L$ (resp.\ $\mathsf{H}_R$) the subgroup of $\mathrm{Diff}(\mathsf{G})$ consisting of left translations $L_{\mathsf{h}}$ (resp.\ right translations $R_{\mathsf{h}}$) by elements $\mathsf{h} \in \mathsf{H}$. \smallskip

We recall the notion of \emph{Samelson space} from \cite{MR4127891}, which we slightly adapt to focus on the complex structure as in \cite{MR994129}.

\begin{definition}[cf.\ \cite{MR994129, MR4127891}]
A \emph{Samelson space} is a pair $(\mathsf{G} = \mathbb{R}^\ell \times \mathsf{K}, I)$, where $\mathsf{K}$ is a simply-connected, semisimple, compact Lie group and $I$ is a Samelson complex structure. The Samelson space $(\mathsf{G}, I)$ is called \emph{isotropic} if it admits a bi-invariant Hermitian metric $Q$, and, in that case, the triple $(\mathsf{G},I,Q)$ is called a \emph{bi-invariant Samelson space}.
\end{definition}

We observe the following properties of bi-invariant Samelson spaces.

\begin{lemma}
Let $(\mathsf{G} = \mathbb{R}^{\ell} \times \mathsf{K},I,Q)$ be a bi-invariant Samelson space. Then, its Bismut connection coincides with the canonical connection of $\mathsf{G}$ whose parallel vector fields are precisely the left-invariant ones. Moreover, the group of holomorphic isometries of $(\mathsf{G},I,Q)$ is $\mathsf{G}_L \rtimes \mathrm{Aut}(\mathsf{G},I,Q)$, with
$$
\mathrm{Aut}(\mathsf{G},I,Q) \coloneqq \{\phi \in \mathrm{Aut}(\mathsf{G}) : \phi^*I = I, \phi^*Q = Q\} \,\, .
$$
\end{lemma}

\begin{proof}
Since $I$ and $Q$ are left-invariant, the canonical connection $\nabla^{\mathsf{G},L}$ preserves the Hermitian structure $(I,Q)$ (see Appendix \ref{app:CSThm} for notation). Moreover, since $Q$ is bi-invariant, $\nabla^{\mathsf{G},L}$ has totally skew-symmetric torsion with respect to $Q$. Therefore, by the uniqueness of the Bismut connection, the first claim follows.

Every holomorphic isometry of $(\mathsf{G},I,Q)$ preserves its Bismut connection and hence belongs to the group $\mathrm{Aff}(\mathsf{G})$ of affine transformations of $(\mathsf{G},\nabla^{\mathsf{G},L})$. The last claim then follows from the fact that $\mathrm{Aff}(\mathsf{G}) = \mathsf{G}_L \rtimes \mathrm{Aut}(\mathsf{G})$ and that the left translations on $\mathsf{G}$ preserve both $I$ and $Q$.
\end{proof}

By \cite[Theorem 9]{MR4564028} and \cite[Proof of Theorem 1]{MR4127891}, the vanishing of the Bismut curvature implies the pluriclosed condition. Consequently, as observed in \cite{MR4127891}, the Cartan--Schouten Theorem (see, e.g., Appendix \ref{app:CSThm}) yields a description of complete Bismut flat manifolds as quotients of bi-invariant Samelson spaces. In what follows, by a \emph{Lie group structure} on a manifold $M$ we mean a pair $(\mathsf{G},\varphi)$ consisting of a Lie group $\mathsf{G}$ and a diffeomorphism $\varphi:\mathsf{G}\to M$.

\begin{theorem} \label{thm:Samelson}
Let $(M^{2n},J)$ be a complex manifold, and let $\pi: \widetilde{M} \to M$ be its universal cover. If $g$ is a complete Bismut flat metric on $(M,J)$, then there exists a Lie group structure $(\mathsf{G},\varphi)$ on $\widetilde{M}$, where $\mathsf{G} = \mathbb{R}^{\ell} \times \mathsf{K}$ for some compact semisimple Lie group $\mathsf{K}$, such that the triple
$$
\big(\mathsf{G}, I \coloneqq (\pi \circ \varphi)^*J, Q \coloneqq (\pi \circ \varphi)^*g\big)
$$
is a bi-invariant Samelson space. Moreover, the Lie group structure $(\mathsf{G},\varphi)$ is uniquely determined up to an automorphism of $\mathsf{G}$ and a left translation.
\end{theorem}

\begin{remark}
If a Samelson space $(\mathsf{G},J)$ admits a complete Bismut flat metric $g$, then, by Theorem \ref{thm:Samelson}, there exists a diffeomorphism $\varphi: \mathsf{G} \to \mathsf{G}$ satisfying $\varphi(\mathsf{e}) = \mathsf{e}$ such that $(\mathsf{G}, I \coloneqq \varphi^*J, Q \coloneqq \varphi^*g)$ is a bi-invariant Samelson space. However, the original Samelson space $(\mathsf{G},J)$, although it admits a Bismut flat metric, need not be isotropic. For example, consider $\mathsf{G} = \mathbb{R} \times \mathsf{SU}(2)$ and a basis $\{Z,H,X,Y\}$ for its Lie algebra $\mathfrak{g} = \mathbb{R} \oplus \mathfrak{su}(2)$ with Lie brackets
$$
[Z,\cdot] = 0 \,\, , \quad
[H,X] = Y \,\, , \quad
[H,Y] = -X \,\, , \quad
[X,Y] = H \,\, .
$$
Then, the linear map $J: \mathfrak{g} \to \mathfrak{g}$ defined by
$$
JZ = Z +2H \,\, , \quad
JH = -Z -H \,\, , \quad
JX = Y \,\, , \quad
JY = -X
$$
is a Samelson complex structure on $\mathfrak{g}$, and the left invariant metric $g$ given in the basis $\{Z,H,X,Y\}$ by
$$
g = \left(\begin{array}{cccc}
2 & -1 & 0 & 0 \\
-1 & 1 & 0 & 0 \\
0 & 0 & 1 & 0 \\
0 & 0 & 0 & 1 
\end{array}\right)
$$
is a Bismut flat metric on $(\mathsf{G},J)$ (see, e.g., Proposition \ref{prop:Bflat}). However, $(\mathsf{G},J)$ is not isotropic. Indeed, if $\tilde{Q}$ were a bi-invariant Hermitian metric, its bi-invariance would imply $\tilde{Q}(Z,H)=0$, and so
$$
0 = \tilde{Q}(Z,H) = \tilde{Q}(JZ,JH) = -\tilde{Q}(Z,Z) -2\tilde{Q}(H,H) < 0
$$
which is impossible. In this case, the diffeomorphism predicted by Theorem \ref{thm:Samelson} is $\varphi(t,\mathsf{k}) = (t,\mathsf{k}\cdot \exp(tH))$.
\end{remark}

Let now $(\mathsf{G},I,Q)$ be a bi-invariant Samelson space. Since $Q$ is $\mathrm{Ad}(\mathsf{G})$-invariant, Schur's Lemma implies that the Riemannian manifold $(\mathsf{G},Q)$ splits isometrically as a product $(\mathsf{G},Q) = (\mathbb{R}^{\ell},Q_0) \times (\mathsf{K},Q_{\mathsf{K}})$, where $Q_0$ is a flat metric on $\mathbb{R}^{\ell}$ and $Q_{\mathsf{K}}$ is a bi-invariant metric on $\mathsf{K}$. Consider a cocompact lattice $\Gamma \subset \mathbb{R}^\ell$, a group homomorphism $\rho : \Gamma \to \mathrm{Iso}(\mathsf{K},Q_{\mathsf{K}})$ and the corresponding left-$\Gamma$ action on $\mathsf{G}$ defined by
\begin{equation} \label{eq:action}
\Theta_{\rho}(\gamma)(t,\mathsf{k}) \coloneqq \big(t +\gamma, \rho(\gamma)(\mathsf{k})\big) \,\, .
\end{equation}
By construction, the action $\Theta_{\rho}$ is free, properly discontinuous, cocompact and isometric. Hence, the quotient space
$$
(M_{\rho},g_{\rho}) \coloneqq (\mathsf{G},Q)/\Theta_{\rho}(\Gamma)
$$
is a smooth compact Riemannian manifold.

\begin{remark} \label{rem:Iso0}
Since $\mathsf{K}$ is compact, the identity component $\mathrm{Iso}^0(\mathsf{K},Q_{\mathsf{K}})$ of $\mathrm{Iso}(\mathsf{K},Q_{\mathsf{K}})$ is compact and the quotient $\mathrm{Iso}(\mathsf{K},Q_{\mathsf{K}})/\mathrm{Iso}^0(\mathsf{K},Q_{\mathsf{K}})$ is finite. Therefore, the composition
$$
\Gamma \overset{\rho}{\longrightarrow} \mathrm{Iso}(\mathsf{K},Q_{\mathsf{K}}) \longrightarrow \mathrm{Iso}(\mathsf{K},Q_{\mathsf{K}})/\mathrm{Iso}^0(\mathsf{K},Q_{\mathsf{K}})
$$
has kernel $\Gamma' \subset \Gamma$ of finite index. Hence, $(\mathsf{G},Q)/\Theta_{\rho}(\Gamma')$ is a finite Riemannian covering of $(M_{\rho},g_{\rho})$ (see, e.g., \cite[Proposition 1.36]{MR1867354}). Thus, up to passing to a finite covering, we may always assume that $\mathrm{Im}(\rho) \subset \mathrm{Iso}^0(\mathsf{K},Q_{\mathsf{K}})$.
\end{remark}

In the next proposition, we characterise when the action $\Theta_{\rho}$ defined in \eqref{eq:action} preserves the Samelson complex structure $I$.

\begin{proposition} \label{prop:rho}
Let $(\mathsf{G} = \mathbb{R}^{\ell} \times \mathsf{K}, I, Q)$ be a bi-invariant Samelson space, let $\Gamma \subset \mathbb{R}^{\ell}$ be a cocompact lattice, let $\rho : \Gamma \to \mathrm{Iso}^0(\mathsf{K},Q_{\mathsf{K}})$
be a group homomorphism, and let $\Theta_{\rho}$ be the corresponding action defined as in \eqref{eq:action}. Then, $\Theta_{\rho}(\gamma)^*I = I$ for all $\gamma \in \Gamma$ if and only if $\mathrm{Im}(\rho) \subset \mathsf{K}_L \cdot \mathsf{T}_R$.
\end{proposition}

\begin{proof}
We recall that
$$
\mathrm{Iso}^0(\mathsf{K},Q_{\mathsf{K}}) =
\mathsf{K}_L \cdot \mathsf{K}_R \simeq (\mathsf{K} \times \mathsf{K})/\Delta_{\mathsf{Z}(\mathsf{K})}  \,\, ,
$$
where $\mathsf{Z}(\mathsf{K})$ is the centre of $\mathsf{K}$, and $\Delta_{\mathsf{Z}(\mathsf{K})} \coloneqq \{(\mathsf{z},\mathsf{z}) : \mathsf{z} \in \mathsf{Z}(\mathsf{K})\}$ (see, e.g., \cite[p.\ 91]{MR0412354}). The if part is then straightforward. To prove the converse statement, we denote by $\mathfrak{g}$, $\mathfrak{k}$, and $\mathfrak{t}$ the Lie algebra of $\mathsf{G}$, $\mathsf{K}$, and $\mathsf{T}$, respectively. We also denote by $\Delta \subset \mathfrak{t}^*$ the root system of $(\mathfrak{k},\mathfrak{t})$, endowed with the Euclidean structure induced by $Q$, and we consider the $Q$-orthogonal decomposition
$$
\mathfrak{g} = \mathbb{R}^{\ell} + \mathfrak{t} + \sum_{\alpha \in \Delta^+} \mathfrak{b}_{\alpha} \,\, ,
$$
where $\Delta^+ \subset \Delta$ is the choice of positive roots induced by $I$, and $\mathfrak{b}_{\alpha}$ is the real root space corresponding to $\alpha \in \Delta^+$. Recall that there is a one-to-one correspondence between the \emph{Weyl chambers of $\Delta$} and the choices of positive roots in $\Delta$, and that the \emph{Weyl group} $\mathsf{W} \coloneqq N_{\mathsf{K}}(\mathsf{T})/\mathsf{T}$ acts simply transitively on the set of Weyl chambers of $\Delta$ (see, e.g., \cite[Section 10]{MR0323842}).

Let now $\gamma \in \Gamma$ be such that $\Theta_{\rho}(\gamma)^*I =I$ and write $\rho(\gamma) = L_{\mathsf{k}}\circ R_{\mathsf{h}}$ for some $\mathsf{k}, \mathsf{h} \in \mathsf{K}$. Denote by $\mathsf{H}$ the closed Lie subgroup of $\mathsf{G}$ generated by $(\mathbb{R}^{\ell} \times \mathsf{T}) \cup \{(0,\mathsf{h})\}$, and by $\mathfrak{h}$ its Lie algebra. By construction, $I$ is $\mathrm{Ad}(\mathsf{H})$-invariant. Moreover, since $\mathsf{H}$ contains the maximal abelian connected subgroup $\mathbb{R}^{\ell} \times \mathsf{T}$ of $\mathsf{G}$, it follows that
$$
\mathfrak{h} = \mathbb{R}^{\ell} +\mathfrak{t} + \sum_{\alpha \in \Delta_{\mathfrak{h}}^+} \mathfrak{b}_{\alpha} \,\, ,
$$
for some subset $\Delta_{\mathfrak{h}}^+ \subset \Delta^+$ of positive roots (see, e.g., \cite[p.\ 150]{MR1064110}). Therefore, $\mathfrak{h}$ is $I$-invariant, and so $\mathfrak{h}$ is abelian. By maximality of $\mathsf{T}$, it follows that the identity component $\mathsf{H}^0$ of $\mathsf{H}$ satisfies $\mathsf{H}^0 = \mathbb{R}^{\ell} \times \mathsf{T}$. This implies that $\mathsf{h}$ normalises $\mathsf{T}$ in $\mathsf{K}$, i.e., $\mathsf{h} \in N_{\mathsf{K}}(\mathsf{T})$. Moreover, since $I$ is $\mathrm{Ad}(\mathsf{h})$-invariant, it follows that $[\mathsf{h}] \in \mathsf{W}$ preserves the Weyl chamber corresponding to $\Delta^+$, and so $[\mathsf{h}] = [\mathsf{e}]$.
\end{proof}

Following \cite{MR4127891}, with a slight modification of the original definition, we introduce the following notion.

\begin{definition}[cf.\ \cite{MR4127891}] \label{def:locSp}
A \emph{local Samelson space} is a quotient
$$
(M_{\rho}, J_{\rho}) \coloneqq (\mathsf{G}, I) / \Theta_{\rho}(\Gamma)
$$
of a Samelson space $(\mathsf{G} = \mathbb{R}^{\ell} \times \mathsf{K}, I)$ by the action $\Theta_{\rho}$ defined as in \eqref{eq:action} induced by a group homomorphism $\rho : \Gamma \to \mathsf{K}_L \cdot \mathsf{T}_R$, for some cocompact lattice $\Gamma \subset \mathbb{R}^{\ell}$. Moreover, a \emph{bi-invariant local Samelson space} is a triple $(M_{\rho},J_{\rho},g_{\rho}) = (\mathsf{G},I,Q)/\Theta_{\rho}(\Gamma)$, where $(\mathsf{G},I,Q)$ is a bi-invariant Samelson space.
\end{definition}

Given a local Samelson space $(M_{\rho}, J_{\rho}) \coloneqq (\mathsf{G}, I) / \Theta_{\rho}(\Gamma)$, we denote by
$$
\pi_{\rho} : (\mathsf{G}, I) \to (M_{\rho}, J_{\rho})
$$
the canonical projection to the quotient. The easiest examples of local Samelson spaces are the compact Lie groups $(\mathbb{R}^{\ell}/\Gamma \times \mathsf{K}, I)$, corresponding to the trivial homomorphism $\rho = \mathrm{Id}_{\mathsf{K}}$.

\smallskip

Finally, Remark \ref{rem:Iso0} and Proposition \ref{prop:rho} lead to the following refinement of \cite[Theorem 1]{MR4127891}, which provides a characterisation of compact Bismut flat manifolds.

\begin{theorem}[cf.\ \cite{MR4127891} Theorem 1] \label{thm:TAMS}
Every compact, connected Bismut flat manifold admits a finite cover which is holomorphically isometric to a bi-invariant local Samelson space $(M_{\rho}, J_{\rho}, g_{\rho})$ as in Definition \ref{def:locSp}.
\end{theorem}

\medskip
\section{Cohomology of local Samelson spaces} \label{sect:cohom}
\setcounter{equation} 0

This section is devoted to the description of the $(1,1)$-Aeppli cohomology of local Samelson spaces.

\subsection{Basic cohomology of local Samelson spaces} \hfill \par

Given a Samelson space $(\mathsf{G} = \mathbb{R}^{\ell} \times \mathsf{K},I)$, we denote by $\mathfrak{f} \coloneqq \mathbb{R}^{\ell} \oplus \mathfrak{t}$ the maximal abelian subalgebra of $\mathfrak{g}$ determined by the Samelson complex structure $I$, and we set $\mathfrak{b} \coloneqq [\mathfrak{f},\mathfrak{g}]$. Since $\mathfrak{t}$ is a maximal abelian subalgebra of $\mathfrak{k}$, $\mathfrak{g}$ splits as a vector space direct sum $\mathfrak{g} = \mathfrak{f} + \mathfrak{b}$, and this decomposition is orthogonal with respect to every left-$\mathsf{G}$ and right-$\mathsf{T}$ invariant metric on $\mathsf{G}$. We also denote by
$$
\check{\pi} : (\mathsf{G}, I) \to (B \coloneqq \mathsf{K}/\mathsf{T}, \check{I})
$$
the holomorphic projection onto the corresponding full flag manifold $(B,\check{I})$. We identify elements of $\mathfrak{g}$ with the corresponding left-invariant vector fields on $\mathsf{G}$. \smallskip

Every local Samelson space is canonically endowed with a transversely K{\"a}hler holomorphic abelian foliation, as shown in the next proposition.

\begin{proposition} \label{prop:transK}
Let $(M_{\rho}, J_{\rho}) = (\mathsf{G}, I) / \Theta_{\rho}(\Gamma)$ be a local Samelson space. Then, every tensor field $T$ on $\mathsf{G}$ which is both left-$\mathsf{G}$ and right-$\mathsf{T}$ invariant descends to a tensor field $(\pi_{\rho})_*T$ on $(M_{\rho}, J_{\rho})$. In particular, the left-invariant vector fields of $\mathfrak{f}$ descend to $M_{\rho}$ and generate a transversely K{\"a}hler holomorphic abelian foliation $\mathcal{F}_{\rho}$ on $(M_{\rho}, J_{\rho})$. Moreover, $(M_{\rho}, J_{\rho})$ admits a $(\pi_{\rho})_*\mathfrak{f}$-invariant Hermitian metric.
\end{proposition}

\begin{proof}
The first claim follows directly from Definition \ref{def:locSp} and the condition $\mathrm{Im}(\rho) \subset \mathsf{K}_L \cdot \mathsf{T}_R$. In particular, every $U \in \mathfrak{f}$ descends to a vector field $(\pi_{\rho})_*U$ on $(M_{\rho}, J_{\rho})$. Since the flows of the vector fields in $\mathfrak{f}$ consist of biholomorphisms of $(\mathsf{G}, I)$, the resulting vector fields form a free, $J_{\rho}$-invariant, abelian Lie algebra of complete real holomorphic vector fields on $M_{\rho}$, and hence generate a holomorphic abelian foliation $\mathcal{F}_{\rho}$.

Let $\omega_0$ be a $\mathsf{K}$-invariant K{\"a}hler metric on $(B,\check{I})$. Its pullback $\check{\pi}^*\omega_0$ on $\mathsf{G}$ is a closed, basic $(1,1)$-form, which is positive in the transverse directions and is left-$\mathsf{G}$ and right-$\mathsf{T}$ invariant. Therefore, it descends to $(M_{\rho},J_{\rho})$, and so $\mathcal{F}_{\rho}$ is transversely K{\"a}hler.

Finally, by averaging a left-invariant Hermitian metric on $(\mathsf{G},I)$ with respect to the right action of $\mathsf{T}$, we obtain a left-$\mathsf{G}$ and right-$\mathsf{T}$ invariant Hermitian metric. Such a metric descends to a $(\pi_{\rho})_*\mathfrak{f}$-invariant Hermitian metric on $(M_{\rho},J_{\rho})$.
\end{proof}

In view of this result, we give the following definition.

\begin{definition}
Let $(M_{\rho},J_{\rho})$ be a local Samelson space. The \emph{canonical foliation of $(M_{\rho},J_{\rho})$} is the transversely K{\"a}hler holomorphic abelian foliation $\mathcal{F}_{\rho}$ introduced in Proposition \ref{prop:transK}.
\end{definition}

In what follows, we characterise the basic cohomology of $(M_{\rho},J_{\rho},\mathcal{F}_{\rho})$. Notice that, although the transverse geometry of $(M_{\rho},\mathcal{F}_{\rho})$ is always locally modelled on $B = \mathsf{K}/\mathsf{T}$, its basic cohomology may a priori jump as $\rho$ varies. Indeed, the space of basic forms $\Omega^{\bullet}(M_{\rho},\mathcal{F}_{\rho})$ may change discontinuously with $\rho$. Our strategy is therefore to relate the basic cohomology of $(M_{\rho},\mathcal{F}_{\rho})$ to the cohomology of the flag manifold $B$. We begin with the de Rham cohomology.

\begin{proposition} \label{prop:cohomflag}
Let $(M_{\rho},J_{\rho})$ be a local Samelson space. Then, there is a canonical isomorphism
$$
H^{\bullet}(M_{\rho},\mathcal{F}_{\rho}) \simeq H^{\bullet}(B)
$$
between the basic de Rham cohomology of $(M_{\rho},\mathcal{F}_{\rho})$ and the de Rham cohomology of $B$.
\end{proposition}

\begin{proof}
The projection $\pi_{\rho} : \mathsf{G} \to M_{\rho}$ is a regular covering, with deck transformation group $\Theta_{\rho}(\Gamma)$. Since the left-invariant distribution on $\mathsf{G}$ spanned by $\mathfrak{f}$ is $\mathrm{Ad}(\mathsf{T})$-invariant, it follows from \eqref{eq:action} and Definition \ref{def:locSp} that $\Theta_{\rho}(\Gamma)$ preserves the foliation $\mathcal{F}$ of $\mathsf{G}$ whose leaves are the $\mathfrak{f}$-orbits. Therefore, the pull-back by $\pi_{\rho}$ defines an isomorphism of cochain complexes
$$
\pi_{\rho}^* : \Omega^{\bullet}(M_{\rho}, \mathcal{F}_{\rho}) \to \Omega^{\bullet}(\mathsf{G}, \mathcal{F})^{\Theta_{\rho}(\Gamma)} \,\, ,
$$
where $\Omega^{\bullet}(\mathsf{G}, \mathcal{F})^{\Theta_{\rho}(\Gamma)}$ denotes the space of $\Theta_{\rho}(\Gamma)$-invariant basic forms on $(\mathsf{G}, \mathcal{F})$. Moreover, $\mathcal{F}$ is the foliation by the fibres of the projection $\check{\pi} : \mathsf{G} \to B$. By \eqref{eq:action}, the action of $\Theta_{\rho}(\Gamma)$ on $\mathsf{G}$ commutes with the right translations by elements of $\mathbb{R}^{\ell} \times \mathsf{T}$, and so it descends to an action on $B$ by left translations induced by elements of $\mathsf{K}$, with respect to which $\check{\pi}$ is $\Theta_{\rho}(\Gamma)$-equivariant. We denote by $\Upsilon$ the ineffective kernel of the left action of $\Theta_{\rho}(\Gamma)$ on $B$, and by $\Lambda$ the closure of $\Theta_{\rho}(\Gamma)/\Upsilon$ in $\mathsf{K}/\mathsf{Z}(\mathsf{K})$.

Therefore, the pull-back by $\check{\pi}$ induces an isomorphism of cochain complexes $$
\check{\pi}^* : \Omega^{\bullet}(B)^{\Lambda} \to \Omega^{\bullet}(\mathsf{G}, \mathcal{F})^{\Theta_{\rho}(\Gamma)} \,\, ,
$$
where $\Omega^{\bullet}(B)^{\Lambda}$ denotes the space of $\Lambda$-invariant forms on $B$.
$$\begin{tikzpicture}[>=Latex,node/.style={}]
\node[node] (A) at (0,2) {$\mathsf{G}$};
\node[node] (B) at (1.5,0.8) {$M_\rho = \mathsf{G}/\Theta_\rho(\Gamma)$};
\node[node] (C) at (-1.5,0) {$B = \mathsf{G}/(\mathbb{R}^{\ell} \times \mathsf{T})$};
\draw[->] (A) -- node[above]{$\pi_{\rho}$} (B);
\draw[->] (A) -- node[left]{$\check{\pi}$} (C);
\end{tikzpicture}$$
The action of $\Lambda$ on $\Omega^{\bullet}(B)$ induces an action on $H^{\bullet}(B)$, and we consequently set
$$
H^{\bullet}(B)^{\Lambda} \coloneqq \{[\alpha] \in H^{\bullet}(B) : \text{$\lambda^*[\alpha] = [\alpha]$ for every $\lambda \in \Lambda$}\} \,\, .
$$
Since $\Lambda$ is compact, a standard averaging procedure (see, e.g., \cite[Theorem 1.28, Theorem 3.28]{MR2403898}) shows that the cohomology of the cochain complex $\Omega^{\bullet}(B)^{\Lambda}$ is isomorphic to $H^{\bullet}(B)^{\Lambda}$, and so this defines a canonical isomorphism
$$
H^{\bullet}(M_{\rho}, \mathcal{F}_{\rho}) \simeq H^{\bullet}(B)^{\Lambda} \,\, .
$$
Since $\mathsf{K}$ is connected, every left translation on $B=\mathsf{K}/\mathsf{T}$ induced by an element of $\mathsf{K}$ is smoothly isotopic to the identity. This implies that the induced action of $\Lambda$ on $H^{\bullet}(B)$ is trivial, and so $H^{\bullet}(B)^{\Lambda} = H^{\bullet}(B)$.
\end{proof}

We recall that the cohomology of flag manifolds is well understood by classical results of Borel \cite{MR0051508}. In particular,
\begin{equation} \label{eq:cohomB}
H^{p,q}_{\bar{\partial}}(B, \check{I}) =
\begin{cases}
\{0\} & \text{if $p \neq q$}, \\
H^{2p}(B) \otimes \mathbb{C} & \text{if $p = q$}.
\end{cases} 
\end{equation}
From this characterisation and Proposition \ref{prop:cohomflag}, we obtain the following corollary.

\begin{corollary} \label{cor:cohomflag}
Let $(M_{\rho},J_{\rho})$ be a local Samelson space. Then, there is a canonical isomorphism
$$
H^{\bullet,\bullet}_{\bar{\partial}}(M_{\rho},J_{\rho},\mathcal{F}_{\rho}) \simeq H^{\bullet,\bullet}_{\bar{\partial}}(B,\check{I})
$$
between the basic Dolbeault cohomology of $(M_{\rho},J_{\rho},\mathcal{F}_{\rho})$ and the Dolbeault cohomology of $(B,\check{I})$.
\end{corollary}

\begin{proof}
The same argument as in the proof of Proposition \ref{prop:cohomflag} yields a canonical isomorphism
$$
H^{\bullet,\bullet}_{\bar{\partial}}(M_{\rho},J_{\rho}, \mathcal{F}_{\rho}) \simeq H^{\bullet,\bullet}_{\bar{\partial}}(B,\check{I})^{\Lambda} \,\, ,
$$
where $\Lambda$ is the compact subgroup of $\mathsf{K}/\mathsf{Z}(\mathsf{K})$ introduced in the proof of Proposition \ref{prop:cohomflag}. Thus, by \eqref{eq:cohomB}, it follows that
$$
H^{p,q}_{\bar{\partial}}(M_{\rho},J_{\rho}, \mathcal{F}_{\rho}) \simeq
H^{p,q}_{\bar{\partial}}(B,\check{I})^{\Lambda} = \{0\} \quad \text{for $p \neq q$} \,\, .
$$
By Proposition \ref{prop:transK}, the canonical foliation $\mathcal{F}_{\rho}$ satisfies the hypotheses of Theorem \ref{thm:thodge}. Hence, by Theorem \ref{thm:thodge}, Proposition \ref{prop:cohomflag}, and \eqref{eq:cohomB}, we obtain
$$
H^{p,p}_{\bar{\partial}}(M_{\rho},J_{\rho},\mathcal{F}_{\rho}) = H^{2p}(M_{\rho},\mathcal{F}_{\rho}) \otimes \mathbb{C} \simeq H^{2p}(B) \otimes \mathbb{C} = H^{p,p}_{\bar{\partial}}(B,\check{I})
$$
and the claim follows.
\end{proof}

By \cite{MR0051508} and Corollary \ref{cor:cohomflag}, the basic Dolbeault cohomology $H^{\bullet,\bullet}_{\bar{\partial}}(M_{\rho},J_{\rho},\mathcal{F}_{\rho})$ of a local Samelson space is then determined as follows.

We denote by $\langle\cdot,\cdot\rangle$ the Cartan--Killing form of $\mathfrak{k}$, by $\mathfrak{k} = \mathfrak{k}_1 + {\dots} +\mathfrak{k}_s$ the splitting of $\mathfrak{k}$ into simple ideals, and we set $\mathfrak{t}_i \coloneqq \mathfrak{t} \cap \mathfrak{k}_i$. We say that a basis $\{u_i\}_{i \in \mathcal{I}}$ of $\mathfrak{f}$ is \emph{adapted} if the index set $\mathcal{I}$ admits a decomposition $\mathcal{I} = \mathcal{I}_0 \sqcup \mathcal{I}_1 \sqcup {\dots} \sqcup \mathcal{I}_s$ so that
$$
u_{i_0} \in \mathbb{R}^{\ell} \quad \text{for all $i_0 \in \mathcal{I}_0$} \,\, , \quad
u_{i_r} \in \mathfrak{t}_r \quad \text{for all $i_r \in \mathcal{I}_r$, for all $1 \leq r \leq s$} \,\, ,
$$
and
$$
\langle u_{i_r}, u_{j_r}\rangle = -\delta_{{i_r}{j_r}} \quad \text{for all $i_r, j_r \in \mathcal{I}_r$, for all $1 \leq r \leq s$} \,\, .
$$
Let $\{u_i\}_{i \in \mathcal{I}}$ be an adapted basis of $\mathfrak{f}$, and let $\{\mu^i\}_{i \in \mathcal{I}}$ be its dual basis, extended to left-invariant $1$-forms on $\mathsf{G}$ by requiring that they vanish on $\mathfrak{b}$. For every $i \in \mathcal{I}$, $\mathrm{d}\mu^i$ descends to a closed $(1,1)$-form $\Omega^i$ on $B = \mathsf{K}/\mathsf{T}$. Notice also that $\Omega^{i_0} = 0$ for all $i_0 \in \mathcal{I}_0$.

Then $H^{p,q}_{\bar{\partial}}(M_{\rho},J_{\rho},\mathcal{F}_{\rho}) = \{0\}$ for $p \neq q$, while $H^{p,p}_{\bar{\partial}}(M_{\rho},J_{\rho},\mathcal{F}_{\rho})$ is generated by the wedge products $\Omega^{i_1} \wedge {\dots} \wedge \Omega^{i_p}$, modulo the ideal generated by the positive-degree polynomials in $\mathbb{C}[\Omega^i : i \in \mathcal{I}_1 \sqcup {\dots} \sqcup \mathcal{I}_s]$ which are invariant by the action of the Weyl group $\mathsf{W} = N_\mathsf{K}(\mathsf{T})/\mathsf{T}$.
Therefore, in low degrees, the basic Dolbeault cohomology of $(M_{\rho},J_{\rho},\mathcal{F}_{\rho})$ is as follows:
\begin{gather}
H^{1,1}_{\bar{\partial}}(M_{\rho},J_{\rho},\mathcal{F}_{\rho}) \simeq \mathrm{span}_\mathbb{C}\left\{\Omega^i : i \in \mathcal{I}_1 \sqcup {\dots} \sqcup \mathcal{I}_s \right\} \,\, , \label{eq:H1,1}\\
H^{2,2}_{\bar{\partial}}(M_{\rho},J_{\rho},\mathcal{F}_{\rho}) \simeq \frac{\mathrm{span}_\mathbb{C}\left\{ \Omega^i \wedge \Omega^j : i,j \in \mathcal{I}_1 \sqcup {\dots} \sqcup \mathcal{I}_s \right\}}{\mathrm{span}_\mathbb{C}\left\{\sum_{i \in \mathcal{I}_r}(\Omega^i)^2 : 1 \leq r \leq s \right\}} \,\, . \label{eq:H2,2}
\end{gather}

\subsection{Aeppli cohomology of local Samelson spaces} \hfill \par

In this subsection, we adapt the results of \cite{Barb24} to compute the $(1,1)$-Aeppli cohomology of local Samelson spaces. More precisely, the cohomological models of \cite{MR1255937, MR3918619}, together with the results of \cite{MR4831838}, allow the Aeppli cohomology $H_A^{\bullet,\bullet}(M_{\rho},J_{\rho})$ to be computed in terms of the basic Dolbeault cohomology $H_{\bar{\partial}}^{\bullet,\bullet}(M_{\rho},J_{\rho},\mathcal{F}_{\rho})$ and the basic curvature forms of $\mathcal{F}_{\rho}$.

In order to state the main result of this subsection, let $(\mathsf{G},I)$ be a Samelson space, and let $S^{1,1}(\mathfrak{g},I)$ be the space of real symmetric $(1,1)$-bilinear forms on $(\mathfrak{g},I)$. We then define
\begin{equation} \label{eq:defB}
\mathcal{B}(\mathfrak{g},I) \coloneqq \{g \in S^{1,1}(\mathfrak{g},I) : \text{$g(\mathfrak{f},\mathfrak{b}) = 0$,  $g|_{\mathfrak{k} \otimes \mathfrak{k}}$ is $\mathrm{Ad}(\mathsf{K})$-invariant}\} \,\, .
\end{equation}
By $\mathrm{Ad}(\mathsf{K})$-invariance and Schur's lemma, every element $g \in \mathcal{B}(\mathfrak{g},I)$ is uniquely determined by its restriction $g^{\mathfrak{f}} \coloneqq g|_{\mathfrak{f} \otimes \mathfrak{f}}$, which in every adapted basis takes the form
\begin{equation} \label{eq:matrixB}
g^{\mathfrak{f}} = \left(\begin{array}{c|ccc}
* & * & \cdots & * \\
\hline
* & b_1 \mathrm{Id}_{\mathfrak{t}_1} & & \\
\vdots & & \ddots & \\
* & & & b_s \mathrm{Id}_{\mathfrak{t}_s} \\
\end{array}\right)
\end{equation}
for some $b_1, {\dots}, b_s \in \mathbb{R}$. Moreover, for every $g \in \mathcal{B}(\mathfrak{g},I)$, we denote by $\omega_g \coloneqq  g(I\cdot,\cdot)$ the corresponding $(1,1)$-form.

\begin{lemma} \label{lem:ddcomega}
Let $\mathcal{B}(\mathfrak{g},I)$ be as in \eqref{eq:defB}, and let $g \in \mathcal{B}(\mathfrak{g},I)$. Then, the only possibly non-zero components of $\mathrm{d}^c\omega_g$ are given by
\begin{equation} \label{eq:dcomega}
\mathrm{d}^c\omega_g(X,Y,Z) = g([X,Y], Z) \,\, , \quad
\mathrm{d}^c\omega_g(X,Y,U) = g([X,Y], U)
\end{equation}
for all $X, Y, Z \in \mathfrak{k}$ and $U \in \mathbb{R}^{\ell}$. Moreover, $\mathrm{d}\mathrm{d}^c\omega_g = 0$.
\end{lemma}

\begin{proof}
Fix $g \in \mathcal{B}(\mathfrak{g},I)$, and recall that
$$
\mathrm{d}^c\omega_g(E_1, E_2, E_3) =
g([IE_1, IE_2], E_3) +g([IE_2, IE_3], E_1) +g([IE_3, IE_1], E_2) \quad \text{for all $E_1, E_2, E_3 \in \mathfrak{g}$} \,\, .
$$
Moreover, since the restriction of the Cartan--Killing form on $\mathfrak{b} \otimes \mathfrak{b}$ is $I$-Hermitian, and $g(\mathfrak{f},\mathfrak{b}) = 0$, a straightforward computation gives
\begin{equation} \label{eq:IXIY}
[IX,IY]_{\mathfrak{f}} =
[IX,IY]_{\mathfrak{t}} =
[X,Y]_{\mathfrak{t}} =
[X,Y]_{\mathfrak{f}}
\quad \text{for all $X, Y \in \mathfrak{b}$}\,\, ,
\end{equation}
where $(\cdot)_{\mathfrak{t}}$ (resp.\ $(\cdot)_{\mathfrak{f}}$) denotes the projection on $\mathfrak{t}$ (resp.\ on $\mathfrak{f}$) with respect to the direct sum decomposition $\mathfrak{g} = \mathbb{R}^{\ell} + \mathfrak{t} + \mathfrak{b}$.

Let us consider $X, Y, Z \in \mathfrak{k}$. Since $I\mathfrak{f} = \mathfrak{f}$, $[\mathfrak{f},\mathfrak{f}] = \{0\}$, and $[\mathfrak{f},\mathfrak{b}] \subset \mathfrak{b}$, it follows that $\mathrm{d}^c\omega_g(X,Y,Z) = 0$ if $X, Y \in \mathfrak{t}$. Since $I$ is $\mathrm{Ad}(\mathsf{T})$-invariant and $g|_{\mathfrak{k} \otimes \mathfrak{k}}$ is  $\mathrm{Ad}(\mathsf{T})$-invariant, if $X \in \mathfrak{t}$ and $Y,Z \in \mathfrak{b}$, by using \eqref{eq:IXIY} we obtain
$$\begin{aligned}
\mathrm{d}^c\omega_g(X, Y, Z)
&= g([IX,IY],Z) +g([IY,IZ],X) +g([IZ,IX],Y) \\
&= g([(IX)_{\mathfrak{t}},IY],Z) +g([(IX)_{\mathfrak{t}},Y],IZ) +g([Y,Z],X) \\
&= g([X,Y],Z) \,\, .
\end{aligned}$$
Finally, since $I\mathfrak{b} = \mathfrak{b}$, $[\mathfrak{b},\mathfrak{b}] \subset \mathfrak{k}$, and $I$ is integrable, if $X,Y,Z \in \mathfrak{b}$ we obtain
$$\begin{aligned}
\mathrm{d}^c\omega_g(X, Y, Z)
&= g([IX,IY],Z) +g([IY,IZ],X) +g([IZ,IX],Y) \\
&= g([IX,IY],Z) -g(I[X,IY],Z) -g(I[IX,Y],Z) \\
&= g([X,Y],Z) \,\, .
\end{aligned}$$
Let us consider $X,Y \in \mathfrak{k}$ and $U \in \mathbb{R}^{\ell}$. Then
$$\begin{aligned}
\mathrm{d}^c\omega_g(X, Y, U)
&= g([IX,IY],U) +g([IY,IU],X) +g([IU,IX],Y) \\
&= g([X,Y],U)
+g([(IU)_{\mathfrak{t}},X],IY) +g([(IU)_{\mathfrak{t}},IX],Y) \\
&= g([X,Y],U) \,\, .
\end{aligned}$$
Moreover, if $U, V \in \mathbb{R}^{\ell}$ and $E \in \mathfrak{g}$,
$$\begin{aligned}
\mathrm{d}^c\omega_g(U,V,E)
&= g([IU,IV],E) +g([IV,IE],U) +g([IE,IU],V) \\
&= g([(IV)_{\mathfrak{t}},IE],U) -g([(IU)_{\mathfrak{t}},IE],V) \\
&= 0
\end{aligned}$$
and so \eqref{eq:dcomega} follows.

Finally, the fact that $\mathrm{d}\mathrm{d}^c\omega_g = 0$ follows from \eqref{eq:dcomega} and the Jacobi identity.
\end{proof}

We observe that, if $\mathcal{B}(\mathfrak{g},I)$ contains a positive definite element, then the positive cone
$$
\mathcal{B}_+(\mathfrak{g},I) \coloneqq \{g \in \mathcal{B}(\mathfrak{g},I) : g >0\}
$$
spans $\mathcal{B}(\mathfrak{g},I)$ as a real vector space. This is always the case when the Samelson space $(\mathsf{G},I)$ is isotropic. Moreover, the following property holds (see Appendix \ref{app:Bflat} for a proof).

\begin{proposition}[\cite{Lau26} Theorem 1.5]
\label{prop:Bflat}
Let $\mathcal{B}(\mathfrak{g},I)$ be as in \eqref{eq:defB}. Every $g \in \mathcal{B}_+(\mathfrak{g},I)$ is Bismut flat.
\end{proposition}

We recall that complex conjugation on $\Omega^{1,1}(M_{\rho},J_{\rho})$ induces a real structure on $H^{1,1}_A(M_{\rho},J_{\rho})$, and we denote by
$$
H^{1,1}_A(M_{\rho},J_{\rho})^{\mathbb{R}} \coloneqq \big\{ [\alpha]_A \in H^{1,1}_A(M_{\rho},J_{\rho}) : [\alpha]_A = [\overline{\alpha}]_A \big\}
$$
the corresponding real form. Every class in $H^{1,1}_A(M_{\rho},J_{\rho})^{\mathbb{R}}$ admits a real representative. We say that a class in $H^{1,1}_A(M_{\rho},J_{\rho})^{\mathbb{R}}$ is \emph{positive} if it admits a positive representative, i.e., a real representative $\alpha$ such that $\alpha(\cdot,J_{\rho}\cdot) > 0$.

\begin{theorem} \label{thm:Bspace}
Let $(M_{\rho},J_{\rho}) = (\mathsf{G},I)/\Theta_{\rho}(\Gamma)$ be a local Samelson space, and let $\mathcal{B}(\mathfrak{g},I)$ be as in \eqref{eq:defB}. For every $g \in \mathcal{B}(\mathfrak{g},I)$, the $(1,1)$-form $\omega_g$ defines a $\mathrm{d}\mathrm{d}^c$-closed form $(\pi_{\rho})_*\omega_g$ on $(M_{\rho},J_{\rho})$, and the map
\begin{equation} \label{eq:mapH11A}
\mathcal{B}(\mathfrak{g},I) \to H^{1,1}_A(M_{\rho},J_{\rho})^{\mathbb{R}} \,\, , \quad
g \mapsto [(\pi_{\rho})_*\omega_g]_A
\end{equation}
is a $\mathbb{R}$-linear isomorphism. Moreover, $g >0$ if and only if $[(\pi_{\rho})_*\omega_g]_A > 0$.
\end{theorem}

\begin{proof}
Fix an adapted basis $\{u_i\}$ for $\mathfrak{f}$, and denote by $\{\mu^i\}$ its dual basis. For every $h \in \mathfrak{f}^* \otimes \mathfrak{f}^*$, we denote by $(h_{ij})$ its associated matrix with respect to the basis $\{u_i\}$. Similarly, for every $E \in \mathrm{End}(\mathfrak{f})$, we denote by $(E^i{}_j)$ its associated matrix, that is,
$$
E\,u_j = u_i \, E^i{}_j \quad \text{for all $1 \leq j \leq \ell +\mathrm{rank}(\mathsf{K})$} \,\, . 
$$

We claim that there exists a quasi-isomorphism of \emph{bi-differential bi-graded algebras} 
\begin{equation}\tag{KT} \label{KT}
\left(H^{\bullet,\bullet}_{\bar{\partial}}(M_{\rho},J_{\rho},\mathcal{F}_{\rho})\otimes \bigwedge\left(\mathfrak{f}^* \otimes \mathbb{C}\right), \delta, \delta^c \right) \overset{\sim}{\longrightarrow} \big(\Omega^{\bullet,\bullet}(M_\rho,J_\rho), \mathrm{d}, \mathrm{d}^c \big) \,\, .
\end{equation}
Here, $\delta = 0$ on $H^{\bullet,\bullet}_{\bar{\partial}}(M_{\rho},J_{\rho},\mathcal{F}_{\rho})$ and $\delta = \mathrm{d}$ on $\mathfrak{f}^* \otimes \mathbb{C}$, since $\mathrm{d}(\mathfrak{f}^* \otimes \mathbb{C})$ is naturally embedded in $H^{1,1}_{\bar{\partial}}(M_{\rho},J_{\rho},\mathcal{F}_{\rho})$. Similarly, $\delta^c = 0$ on $H^{\bullet,\bullet}_{\bar{\partial}}(M_{\rho},J_{\rho},\mathcal{F}_{\rho})$ and $\delta^c = \mathrm{d}^c$ on $\mathfrak{f}^* \otimes \mathbb{C}$, since $\mathrm{d}^c(\mathfrak{f}^* \otimes \mathbb{C})$ is naturally embedded in $H^{1,1}_{\bar{\partial}}(M_{\rho},J_{\rho},\mathcal{F}_{\rho})$. We refer to the left hand side of \eqref{KT} as the \emph{KT-model}. Indeed, by \cite[Theorem 4.13]{MR3918619}, \eqref{KT} induces an isomorphism in the Dolbeault cohomology. Moreover, since the KT-model is symmetric by conjugation, it induces an isomorphism in the conjugate Dolbeault cohomology as well. It thus follows from \cite[Theorem C]{MR4831838} that \eqref{KT} also computes the Aeppli cohomology. Accordingly, we denote by
$$
\widehat{H}^{\bullet,\bullet}_A \coloneqq \frac{\mathrm{Ker}\big(\delta\delta^c\big) }{\mathrm{Im}\big(\delta\big) +\mathrm{Im}\big(\delta^c\big)}
$$
the Aeppli cohomology of the KT-model.

By \eqref{eq:H1,1} the cohomology $H^{1,1}_{\bar{\partial}}(M_{\rho},J_{\rho},\mathcal{F}_{\rho})$ is generated by the classes of $\Omega^i$. Moreover, by construction of the KT-model, the following facts hold: 
\begin{itemize}
\item[$i)$] $\delta \mu^i =       [\Omega^i]_{\bar{\partial}}$ for every $1 \leq i \leq \ell +r$, and $\Omega^i = 0$ for every $1 \leq i \leq \ell$;
\item[$ii)$] $\delta^c \mu^i = I^i{}_p [\Omega^p]_{\bar{\partial}}$ for every $1 \leq i \leq \ell +r$;
\item[$iii)$] if $\sigma \in \bigwedge^{1,1}(\mathfrak{f}^* \otimes \mathbb{C})$ verifies $\delta\delta^c\sigma = 0$ and $\sigma \neq 0$, then the class of $\sigma$ in $\widehat{H}^{1,1}_A$ is non-zero.
\end{itemize}
Recall that $H^{1,0}_{\bar{\partial}}(M_{\rho},J_{\rho},\mathcal{F}_{\rho})=H^{0,1}_{\bar{\partial}}(M_{\rho},J_{\rho},\mathcal{F}_{\rho})=0$. Therefore, the only elements of the KT-model in bi-degree $(1,1)$ are either purely horizontal, which are exact by $i)$, or purely vertical.
Thus, by $iii)$, each class in $\widehat{H}^{1,1}_A$ admits a unique $\delta\delta^c$-closed representative in $\bigwedge^{1,1}(\mathfrak{f}^* \otimes \mathbb{C})$. Let us then observe that every element of $\bigwedge^{1,1}(\mathfrak{f}^* \otimes \mathbb{C})$ is of the form
$$
\sigma_C = -\frac{1}{2} C_{ij}\, \mu^i \wedge \mu^j \,\, ,
$$
for some skewsymmetric matrix $(C_{ji})$ satisfying $C_{ip}I^p{}_j = C_{jp}I^p{}_i$. Therefore, we obtain
\begin{align*}
\delta\delta^c\sigma_C
&= -\frac{1}{2} \delta\delta^c\big(C_{ij}\, \mu^i \wedge \mu^j\big) \\
&= -\frac{1}{2} \delta \big(C_{ij}\, I^i{}_p\, [\Omega^p]_{\bar{\partial}} \wedge \mu^j -C_{ij}\,I^j{}_q\, \mu^i \wedge [\Omega^q]_{\bar{\partial}}\big) \\
&= \frac{1}{2} \big(C_{jp}\,I^p{}_i\, [\Omega^i]_{\bar{\partial}} \wedge [\Omega^j]_{\bar{\partial}} +C_{jq}\,I^q{}_i\, [\Omega^i]_{\bar{\partial}} \wedge [\Omega^j]_{\bar{\partial}}\big) \\
&= C_{ip}\,I^p{}_j\, [\Omega^i \wedge \Omega^j]_{\bar{\partial}} \,\, . 
\end{align*}
By \eqref{eq:H2,2}, it follows that $C_{ip}\,I^p{}_j\, [\Omega^i \wedge \Omega^j]_{\bar{\partial}} = 0$ if and only if the matrix $(C_{ip}\,I^p{}_j)$ is of the form \eqref{eq:matrixB} for some $b_1, {\dots}, b_s \in \mathbb{C}$. Therefore, $\delta\delta^c\sigma_C = 0$ if and only if $\sigma_{C} = g^{\mathfrak{f}}(I\cdot,\cdot)$ for some $g \in \mathcal{B} \otimes \mathbb{C}$. This yields a $\mathbb{C}$-linear isomorphism $\mathcal{B} \otimes \mathbb{C} \simeq \widehat{H}^{1,1}_A \simeq H^{1,1}_A(M_{\rho},J_{\rho})$, and, in particular, $\dim_{\mathbb{R}}\mathcal{B} = \dim_{\mathbb{R}}H^{1,1}_A(M_{\rho},J_{\rho})^{\mathbb{R}}$. \smallskip

Since $\omega_g$ is left-$\mathsf{G}$ and right-$\mathsf{T}$ invariant, it descends to the quotient and defines a $(1,1)$-form $(\pi_{\rho})_*\omega_g$ on $(M_\rho,J_{\rho})$. By Lemma \ref{lem:ddcomega}, $(\pi_{\rho})_*\omega_g$ is $\mathrm{d}\mathrm{d}^c$-closed, and so the $\mathbb{R}$-linear map \eqref{eq:mapH11A} is well-defined. To prove injectivity, suppose that $(\pi_{\rho})_*\omega_g = \mathrm{d}\alpha +\mathrm{d}^cJ_{\rho}\alpha$ for some $\alpha \in \Omega^1(M_{\rho})$. Since $(M_{\rho},J_{\rho})$ admits Hermitian metrics preserved by all vector fields $(\pi_{\rho})_*U$, for $U \in \mathfrak{f}$, the closure $\mathsf{F}_{\rho}$ of the group generated by their flows is a compact torus. Since $(\pi_{\rho})_*\omega_g$ is $\mathsf{F}_{\rho}$- invariant, by averaging we may assume that $\alpha$ is $\mathsf{F}_{\rho}$-invariant as well. It then follows that
$$
g(U,V) = ((\pi_{\rho})_*\omega_g)((\pi_{\rho})_*U,J_{\rho}((\pi_{\rho})_*V)) = 0 \quad \text{for all $U, V \in \mathfrak{f}$} \,\, ,
$$
and so $g = 0$. Therefore, the map \eqref{eq:mapH11A} is injective and, by dimensional reasons, it is also surjective.

It remains to show that, if $[(\pi_{\rho})_*\omega_g]_A >0$, then $g>0$. Let then $\beta \in \Omega^1(M_{\rho})$ be such that $(\pi_{\rho})_*\omega_g + \mathrm{d}\beta +\mathrm{d}^cJ_{\rho}\beta >0$. By the same averaging argument as above, we may assume that $\beta$ is $\mathsf{F}_{\rho}$-invariant. Therefore,
$$
g(U,U) = ((\pi_{\rho})_*\omega_g + \mathrm{d}\beta +\mathrm{d}^cJ_{\rho}\beta)((\pi_{\rho})_*U,J_{\rho}((\pi_{\rho})_*U)) > 0 \quad \text{for all $U \in \mathfrak{f} \setminus \{0\}$} \,\, ,
$$
which implies that $g > 0$.
\end{proof}

\begin{corollary}
Let $(M_{\rho},J_{\rho})$ be a local Samelson space. If $(M_{\rho},J_{\rho})$ admits a pluriclosed metric, then it admits a Bismut flat metric. In this case, the Bismut flat metrics on $(M_{\rho},J_{\rho})$ generate the cohomology $H^{1,1}_A(M_{\rho},J_{\rho})^{\mathbb{R}}$.
\end{corollary}

\begin{proof}
Since $(M_{\rho},J_{\rho})$ is compact, the existence of a pluriclosed metric implies the existence of a positive class in $H^{1,1}_A(M_{\rho},J_{\rho})^{\mathbb{R}}$. By Theorem \ref{thm:Bspace}, it follows that $(M_{\rho},J_{\rho})$ admits a Bismut flat metric, and so the claim follows.
\end{proof}

\medskip
\section{Proofs of the main results} \label{sect:final}
\setcounter{equation} 0

We exploit here the cohomological description of the cone of pluriclosed metrics of compact Bismut flat manifolds obtained in Theorem \ref{thm:Bspace}. Building on the result in \cite{GFJS} the existence of a Bismut flat metric in any positive Aeppli class proves Theorem \ref{thmint:MAIN-A} as follows.

\begin{proof}[Proof of Theorem \ref{thmint:MAIN-A}]
Let $(M,J)$ be a compact complex manifold that admits a Bismut flat metric. By Theorem \ref{thm:TAMS}, there exists a finite holomorphic covering $\pi: (M_{\rho},J_{\rho}) \to (M,J)$ whose total space $(M_{\rho},J_{\rho}) = (\mathsf{G},I)/\Theta_{\rho}(\Gamma)$ is a local Samelson space. The pull-back by $\pi$ induces a one-to-one correspondence between the cone $\mathscr{P}$ of pluriclosed metrics on $(M,J)$ and the cone $\mathscr{P}^{\pi}_{\rho}$ of pluriclosed metrics on $(M_{\rho},J_{\rho})$ that descend through $\pi$. Since the pluriclosed flow equation is preserved under pull-back by holomorphic coverings, and solutions are unique, the property of descending through $\pi$ is preserved along the flow. In particular, $\{\omega_t\}_{t \in [0,T)}$ is the pluriclosed flow solution emanating from $\omega_0 \in \mathscr{P}$ if and only if $\{\pi^*\omega_t\}_{t \in [0,T)}$ is the pluriclosed solution emanating from $\pi^*\omega_0 \in \mathscr{P}^{\pi}_{\rho}$.

Let $\omega_t$ be a pluriclosed flow solution on $(M,J)$. By Theorem \ref{thm:Bspace}, there exists a unique $g \in \mathcal{B}_+(\mathfrak{g},I)$ such that the Hermitian metric $(\pi_{\rho})_*\omega_g$ lies in the Aeppli class $[\pi^*\omega_0]_A \in H^{1,1}_A(M_{\rho},J_{\rho})$. Moreover, the metric $(\pi_{\rho})_*\omega_g$ is Bismut flat by Proposition \ref{prop:Bflat}. By \cite[Theorem 1.2]{GFJS}, $\pi^*\omega_t$ exists for all $t \geq 0$ and converges smoothly to a Bismut flat metric on $(M_{\rho},J_{\rho})$ as $t \to +\infty$. Since $\mathscr{P}^{\pi}_{\rho}$ is pluriclosed flow invariant, this limit is of the form $\pi^*\omega_{\infty}$ for some Bismut flat metric $\omega_{\infty}$ on $(M,J)$. Finally, we observe that $\omega_t \in [\omega_0]_A$ for all $t \geq 0$ since the first Chern class of $(M,J)$ vanishes in the Aeppli cohomology.
\end{proof}

As a direct consequence of Theorem \ref{thmint:MAIN-A}, the static points of the pluriclosed flow on compact complex manifolds admitting a Bismut flat metric are themselves Bismut flat.

\begin{proof}[Proof of Corollary \ref{corint:MAIN-B}]
Let $(M,J)$ be a compact complex manifold that admits a Bismut flat metric, and let $\omega_0$ be a Bismut Hermitian Einstein metric on $(M,J)$. By Theorem \ref{thmint:MAIN-A}, the static solution emanating from $\omega_0$ converges to a Bismut flat metric. Hence, $\omega_0$ is Bismut flat itself.
\end{proof}

\bigskip
\appendix

\section{} \label{appendix}

\subsection{The Cartan--Schouten Theorem}
\label{app:CSThm} \hfill \par

In this appendix, we recall the celebrated Cartan--Schouten Theorem for flat metric connections with closed totally skew-symmetric torsion \cite{CS1, CS2} (see also \cite[Theorem 2.2]{MR2651537}). The proof given below derives this result from Palais' theorem on the global integration of Lie algebra actions \cite{MR0121424}. \smallskip

Let $\mathsf{G}$ be a connected Lie group. Then, $\mathsf{G}$ carries two canonical connections, denoted by $\nabla^{\mathsf{G},L}$ and $\nabla^{\mathsf{G},R}$, characterized by the property that their parallel vector fields are precisely the left-invariant and right-invariant vector fields, respectively. More generally, a tensor field on $\mathsf{G}$ is left-invariant if and only if it is $\nabla^{\mathsf{G},L}$-parallel, and right-invariant if and only if it is $\nabla^{\mathsf{G},R}$-parallel. Both connections are flat and have parallel torsion.

\begin{theorem}[Cartan--Schouten Theorem] \label{thm:CS}
Let $(M^n, g, p_0)$ be a pointed, complete, simply-connected Riemannian manifold, and let $H \in \Omega^3(M)$. Consider the corresponding connections
$$
\nabla^+ \coloneqq D +\tfrac{1}{2}g^{-1}H \,\, , \quad \nabla^- \coloneqq D -\tfrac{1}{2}g^{-1}H \,\, ,
$$
and denote by $R^{\pm}$ the curvature of $\nabla^{\pm}$. If $R^+ = \mathrm{d}H = 0$, then there exists a pair $(\mathsf{G},\varphi)$ consisting of a Lie group $\mathsf{G}$ and a diffeomorphism $\varphi : \mathsf{G} \to M$ such that $\varphi(\mathsf{e}) = p_0$ and $\varphi^*\nabla^{+} = \nabla^{\mathsf{G},L}$. Moreover, the following properties hold.
\begin{itemize}
\item[$i)$] The group $\mathsf{G}$ is of the form $\mathsf{G} = \mathbb{R}^{\ell} \times \mathsf{K}$, where $\mathsf{K}$ is a compact, simply-connected, semisimple Lie group, and the metric $\varphi^*g$ is bi-invariant.
\item[$ii)$] $R^- = \nabla^-H = \nabla^+H = 0$ and $\varphi^*\nabla^{-} = \nabla^{\mathsf{G},R}$.
\item[$iii)$] The isomorphism class of $\mathsf{G}$ depends only on $M$, and not on the data $(g,H)$. Moreover, $\varphi$ is uniquely determined by $\nabla^+$ up to an automorphism of $\mathsf{G}$.
\end{itemize}
\end{theorem}

\begin{proof}
Set $T \coloneqq g^{-1}H$. Since $M$ is simply-connected and $R^{+} = 0$, the space $\Gamma_{\nabla^+}(TM)$ of $\nabla^{+}$-parallel vector fields on $M$ is finite-dimensional, and the evaluation map $\mathrm{ev}_{p_0}^+ : \Gamma_{\nabla^+}(TM) \to T_{p_0}M$ is a linear isomorphism. Moreover, we have
$$
[X,Y] = -T(X,Y) \quad \text{for all $X, Y \in \Gamma_{\nabla^+}(TM)$} \,\, .
$$
By \cite[Proposition 2.1]{MR4817733}, we have $\nabla^+T = 0$. Hence, it follows that $\Gamma_{\nabla^+}(TM)$ is an $n$-dimensional real Lie algebra. Furthermore, since $H$ is a $3$-form, every $X \in \Gamma_{\nabla^+}(TM)$ is a Killing vector field. Since $g$ is complete, every $X \in \Gamma_{\nabla^+}(TM)$ is also complete.

By \cite[Lemma 16]{MR4956729}, we obtain $R^- = 0$, and so by using again \cite[Proposition 2.1]{MR4817733} it follows that $\nabla^-H = 0$. Arguing as above, the space $\Gamma_{\nabla^-}(TM)$ of $\nabla^-$-parallel vector fields on $M$ is an $n$-dimensional real Lie algebra of complete Killing vector fields, with Lie bracket
$$
[X,Y] = +T(X,Y) \quad \text{for all $X, Y \in \Gamma_{\nabla^-}(TM)$} \,\, ,
$$
and the evaluation map $\mathrm{ev}_{p_0}^- : \Gamma_{\nabla^-}(TM) \to T_{p_0}M$ is a linear isomorphism.

Notice that the map $(\mathrm{ev}_{p_0}^-)^{-1} \circ \mathrm{ev}_{p_0}^+ : \Gamma_{\nabla^+}(TM) \to \Gamma_{\nabla^-}(TM)$ is a Lie algebra anti-isomorphism. Therefore, by Palais' Theorem \cite{MR0121424}, there exist a simply-connected Lie group $\mathsf{G}$ with Lie algebra $\mathfrak{g}$, a simply transitive isometric left-$\mathsf{G}$ action $\Theta^{L}: \mathsf{G} \times M \to M$, and a simply transitive isometric right-$\mathsf{G}$ action $\Theta^{R}: M \times \mathsf{G} \to M$, such that the corresponding infinitesimal actions induce, respectively, a Lie algebra anti-isomorphism $\Theta^L_* : \mathfrak{g} \to \Gamma_{\nabla^-}(TM)$ and a Lie algebra isomorphism $\Theta^R_* : \mathfrak{g} \to \Gamma_{\nabla^+}(TM)$. The evaluation at $p_0$ induces two diffeomorphisms $\varphi^L, \varphi^R : \mathsf{G} \to M $ defined by
$$
\varphi^L(\mathsf{g}) \coloneqq \Theta^L(\mathsf{g},p_0) \,\, , \quad \varphi^R(\mathsf{g}) \coloneqq \Theta^R(p_0,\mathsf{g}) \,\, .
$$
A direct computation shows that, for every $X^{\pm} \in \Gamma_{\nabla^{\pm}}(TM)$, one has
$$\begin{aligned}
[X^+,X^-] &= D_{X^+}X^- -D_{X^-}X^+ \\
&= \nabla^-_{X^+}X^- +\tfrac{1}{2}T(X^+,X^-) -\nabla^+_{X^-}X^+ +\tfrac{1}{2}T(X^-,X^+) \\
&= 0
\end{aligned}$$
and hence the two actions $\Theta^L$ and $\Theta^R$ commute. In particular, this implies that $F \coloneqq (\varphi^{R})^{-1} \circ \varphi^{L} \in \mathrm{Aut}(\mathsf{G})$. We then set $\varphi \coloneqq \varphi^R$, which implies that $\varphi^L = \varphi \circ F$.

By construction, we have $\varphi^*\nabla^{+} = \nabla^{\mathsf{G},L}$ and $\varphi(\mathsf{e}) = p_0$. Moreover, the actions $\Theta^L$ and $\Theta^R$ on $M$ correspond through $\varphi$, respectively, to the left translations twisted by $F$ and the right translations on $\mathsf{G}$. That is,
$$
\varphi^{-1} \circ \Theta^L \circ (\mathrm{Id}_{\mathsf{G}} \times \varphi) : (\mathsf{g}, \mathsf{h}) \mapsto F(\mathsf{g}) \cdot \mathsf{h} \,\, , \quad
\varphi^{-1} \circ \Theta^R \circ (\varphi \times \mathrm{Id}_{\mathsf{G}}) : (\mathsf{h}, \mathsf{g}) \mapsto \mathsf{h} \cdot \mathsf{g} \,\, .
$$
Since $\Theta^L$ and $\Theta^R$ are both isometric, and $F \in \mathrm{Aut}(\mathsf{G})$, claim $i)$ follows. Furthermore, by construction we have $(\varphi^L)^*\nabla^{-} = \nabla^{\mathsf{G},R}$, and so
$$
\nabla^{\mathsf{G},R} = (F^{-1})^*\nabla^{\mathsf{G},R} = (F^{-1})^*(\varphi^L)^*\nabla^{-} = \varphi^*\nabla^{-} \,\, ,
$$
which concludes the proof of claim $ii)$. The first part of claim $iii)$ follows by \cite{MR0478188}. Finally, let $\tilde{\varphi}: \mathsf{G} \to M$ be another diffeomorphism such that $\tilde{\varphi}(\mathsf{e}) = p_0$ and $\tilde{\varphi}^*\nabla^{+} = \nabla^{\mathsf{G},L}$. Then, $A \coloneqq \tilde{\varphi}^{-1} \circ \varphi$ is an affine transformation of $(\mathsf{G}, \nabla^{\mathsf{G},L})$ that fixes the identity $\mathsf{e} \in \mathsf{G}$, and so $A \in \mathrm{Aut}(\mathsf{G})$.
\end{proof} 

\subsection{Proof of Proposition \ref{prop:Bflat}} \label{app:Bflat} \hfill \par

In this appendix, we provide a proof of Proposition \ref{prop:Bflat}. More precisely, let $\mathcal{B}(\mathfrak{g},I)$ be the space defined in \eqref{eq:defB}, and fix a positive definite metric $g \in \mathcal{B}_+(\mathfrak{g},I)$. We show that $g$ is Bismut flat.

\smallskip 

By the Koszul formula, the Levi-Civita connection $D$ of $g$ is given by
$$
2g(D_{E_1}E_2,E_3) = g([E_1,E_2],E_3) -g([E_2,E_3],E_1) +g([E_3,E_1],E_2)
$$
for all $E_1, E_2, E_3 \in \mathfrak{g}$. Therefore, the only non-zero components of $D$ are
$$
D_XY = \tfrac{1}{2}[X,Y] \,\, , \quad
2g(D_UX,Y) = -g([X,Y],U) \,\, , \quad
2g(D_XU,Y) = -g([X,Y],U) \,\, .
$$
for $X, Y, Z \in \mathfrak{k}$ and $U \in \mathbb{R}^{\ell}$. Moreover, by \eqref{eq:Bismutcon} and \eqref{eq:dcomega}, it follows that the only non-zero component of the Bismut connection $\nabla$ is
$$
g(\nabla_UX,Y) = -g([X,Y],U) \quad \text{for $X,Y \in \mathfrak{k}$ and $U \in \mathbb{R}^{\ell}$.}
$$
Finally, the only potentially non-zero component of the Bismut curvature $R$ is $g(R(U,V)X,Y)$, for $X, Y \in \mathfrak{k}$ and $U, V \in \mathbb{R}^{\ell}$. If $\{e_i\}$ denotes a $g$-orthonormal basis for $\mathfrak{b}$ and $\{v_j\}$ denotes a $g$-orthonormal basis for $\mathfrak{t}$, we get
$$\begin{aligned}
g(\nabla_U\nabla_VX,Y)
&= -\sum_{i} g([X,e_i],V)\,g([Y,e_i],U) \\
&= -\sum_{i,j,k} g([X,e_i],v_j)\,g([Y,e_i],v_k)\,g(V,v_j)\, g(U,v_k) \\
&= -\sum_{i,j} g([X,v_i],[Y,v_j])\,g(V,v_i) \,g(U,v_j) \\
\end{aligned}$$
and so
$$\begin{aligned}
g(R(U,V)X,Y) &= g(\nabla_U\nabla_VX,Y) -g(\nabla_V\nabla_UX,Y) \\
&= -\sum_{i,j} g([X,v_i],[Y,v_j])\,g(V,v_i) \,g(U,v_j) +\sum_{i,j} g([X,v_i],[Y,v_j])\,g(U,v_i) \,g(V,v_j) \\
&= \sum_{i,j} g([Y,[X,v_i]]+[X,[v_i,Y]],v_j)\,g(V,v_i) \,g(U,v_j) \\
&= \sum_{i,j} g([v_i,[X,Y]],v_j)\,g(V,v_i) \,g(U,v_j) \\
&= 0 \,\, ,
\end{aligned}$$
which concludes the proof.

\end{document}